\documentclass[11pt]{article}
\usepackage[a4paper,margin=29mm,top=28mm,bottom=29mm]{geometry}
\usepackage{amsmath,amssymb,amsthm}
\usepackage{xcolor}
\definecolor{linkblue}{RGB}{22,56,135}
\usepackage[colorlinks=true,linkcolor=linkblue,citecolor=linkblue,urlcolor=linkblue,
  bookmarksnumbered=true, pdfdisplaydoctitle=true,
  pdfauthor={Zhen Liu, Caihong Yang, Qinghou Zeng},
  pdftitle={Shortening a Hamilton cycle by one vertex}]{hyperref}
\newtheorem{theorem}{Theorem}[section]
\newtheorem{lemma}[theorem]{Lemma}
\newtheorem{corollary}[theorem]{Corollary}
\newtheorem{proposition}[theorem]{Proposition}
\newtheorem{question}[theorem]{Question}
\newcommand{\HH}{\mathcal H}
\newcommand{\PP}{\mathcal P}
\newcommand{\cfs}{\cite{CFS}}
\newcommand{\proofpart}[2]{%
  \par\medskip\noindent\textbf{Part~#1. #2.}\enspace\ignorespaces}

\newcommand{\vertexat}[2]{\put(#1,#2){\makebox(0,0){$\bullet$}}}
\newcommand{\labelat}[3]{\put(#1,#2){\makebox(0,0){\small $#3$}}}
\newcommand{\hseg}[3]{\put(#1,#2){\rule[-.32pt]{#3pt}{.64pt}}}
\newcommand{\vseg}[3]{\put(#1,#2){\rule{.68pt}{#3pt}}}
\newcommand{\dashseg}[3]{\multiput(#1,#2)(5,0){#3}{\rule{2.7pt}{.5pt}}}
\title{Cycles of length $n-1$ in Hamiltonian graphs with small independence number}
\author{%
  Zhen Liu\thanks{Center for Discrete Mathematics, Fuzhou University,
    Fuzhou, Fujian 350003, China.
    \newline Email:~\href{mailto:1552580575@qq.com}{1552580575@qq.com}}%
  \qquad
  Caihong Yang\thanks{School of Mathematics and Physics,
    China University of Geosciences, Wuhan, China.
    Research supported by the Scientific Research Funds at China University
    of Geosciences (Wuhan) (Project No.~2026039).
    \newline Email:~\href{mailto:yangch@cug.edu.cn}{yangch@cug.edu.cn}}%
  \qquad
  Qinghou Zeng\thanks{Center for Discrete Mathematics, Fuzhou University,
    Fuzhou, Fujian 350003, China.
    Research supported by National Key R\&D Program of China
    (Grant No.~2023YFA1010202) and National Natural Science Foundation
    of China (Grant No.~12371342).
    \newline Email:~\href{mailto:zengqh@fzu.edu.cn}{zengqh@fzu.edu.cn}}%
}
\date{}

\makeatletter
\renewcommand{\@maketitle}{%
  \begin{center}
    {\LARGE\bfseries \@title\par}
    \vspace{8pt}
    {\large \@author\par}
  \end{center}%
}
\makeatother

\begin{document}
\maketitle

\begin{abstract}
Keevash and Sudakov asked
whether every Hamiltonian graph on $n$ vertices
with independence number at most $n/C$ contains a cycle of length $n-1$,
for some absolute constant $C$. The question was restated by Dragani\'c,
Munh\'a Correia and Sudakov and by
Letzter. We give an affirmative answer. In fact,
if $G$ has a Hamilton path with ends $s$ and $t$, then for all but
$O(\alpha(G))$ vertices $v$ other than $s$ and $t$, the graph $G-v$ has
a Hamilton path with the same ends. The order of this bound is best possible.
Our proof uses a construction of Chen, Folz and Shan for highly tough graphs.
We adapt it to find a cycle containing a prescribed matching, and use two
spanning trees to join pieces of the original path.
\end{abstract}

\section{Introduction}\label{sec:intro}

A Hamilton cycle visits every vertex of a graph $G$. Can a cycle in
the same graph miss exactly one? Such a cycle exists precisely when
$G-v$ is Hamiltonian for some vertex $v$. In the complete bipartite
graph $K_{m,m}$ every cycle uses equally many vertices from the two
classes, so deleting any vertex destroys Hamiltonicity. This example
lies at the density threshold in Bondy's theorem~\cite{Bondy}. Among
Hamiltonian graphs on $n$ vertices with at least $n^2/4$ edges, the
balanced complete bipartite graph is the only exception to
\emph{pancyclicity}, the existence of cycles of every length from $3$ to $n$.

A local degree condition singles out $n-1$ even more sharply.
Schmeichel and Hakimi~\cite{SH} proved that if two consecutive vertices
of a Hamilton cycle in a nonbipartite graph have degree sum at least
$n$, then every length from $3$ to $n$ occurs with the possible
exception of $n-1$. A second long cycle is easier to force. Every
Hamiltonian graph of minimum degree at least three has, besides a given
Hamilton cycle, a cycle of length $n-o(n)$~\cite{GKN}. Yet for each
fixed $r$, Zhan~\cite{Zhan} constructed Hamiltonian graphs of minimum
degree linear in $n$ missing every length from $n-r$ to $n-1$.

In $K_{m,m}$, half the vertices form an independent set. Keevash and
Sudakov~\cite{KS} asked in 2010 whether some vertex can
always be omitted when every independent set is small compared with
$n$. Write $k=\alpha(G)$ for the largest size of an independent set.

\begin{question}\label{q:ks}
Is there an absolute constant $C$ such that every Hamiltonian graph on
$n\ge C\alpha(G)$ vertices has a cycle of length $n-1$?
\end{question}

Dragani\'c, Munh\'a Correia and Sudakov~\cite{DMS} returned to this question and Letzter~\cite{Letzter} posed it again
after proving, for large graphs, the conjecture of Jackson and
Ordaz~\cite{JO} that pancyclicity follows when the vertex-connectivity
$\kappa(G)$ exceeds $\alpha(G)$. The earlier result of Dragani\'c,
Munh\'a Correia and Sudakov~\cite{DMSconnect} required
$\kappa(G)\ge(1+\varepsilon)\alpha(G)$ for fixed $\varepsilon>0$ and
sufficiently large $n$. We answer Question~\ref{q:ks} affirmatively.
In fact, if we fix the ends of a Hamilton path, all but $O(k)$ of its
internal vertices can be omitted while keeping those ends.

The extremal example for pancyclicity helps explain why the answer
might be linear in $k$. Arrange $k\ge3$ cliques of order $2k-2$ in a
circle and join successive cliques by single edges, using two distinct
ends in each clique~\cite{DMS,KS}. The resulting Hamiltonian graph has
$2k^2-2k$ vertices and independence number $k$. It misses length
$2k-1$, since a cycle that leaves a clique must go all the way around
the circle and use at least two vertices of every clique. This example
gives the lower bound for the asymptotic threshold $(2+o(1))k^2$ for
pancyclicity~\cite{DMS}. Yet to obtain length $n-1$ one need only skip
a single vertex inside a clique.

A one-vertex shortening theorem can be used repeatedly. The vertices
left on a shorter cycle induce a Hamiltonian graph of independence
number at most $k$, so we can shorten again while the order remains
above the threshold. Keevash and Sudakov~\cite[Section~4]{KS} observed
that a positive answer to Question~\ref{q:ks}, together with their
results on shorter cycles, would give the quadratic order of growth conjectured
by Erd\H{o}s~\cite{Erdos}. At the short end of the range, Erd\H{o}s
used a Ramsey bound of Bondy and Erd\H{o}s~\cite{BondyErdos}. In the
sharp result of~\cite[Section~3.1]{DMS}, cycle--complete Ramsey
estimates~\cite{EFRS,KLS} already give all lengths from $3$ to
$(2+\varepsilon)k$ when $n\ge(2+\varepsilon)k^2$ and $k$ is sufficiently
large in terms of $\varepsilon>0$.

For the length $n-1$ itself, Erd\H{o}s's argument gives a cubic
bound in $k$ for one deletion~\cite{Erdos,KS}. Lee and
Sudakov~\cite{LS} obtained an $(n-1)$-cycle through any
prescribed set of at most $20k^2$ vertices when $n\ge Ck^{7/3}$.
Dankovics~\cite{Dankovics} lowered the bound to $Ck^{11/5}$.
Faudree, Gould, Jacobson and Lesniak~\cite{FGJL} used degree conditions
to find cycles of prescribed lengths through a specified vertex set.
For edges, a theorem of Faudree, Gould and Jacobson~\cite{FGJ}
gives every length from $4$ to $n$ through any specified edge whenever
$n\ge5$ and every pair of nonadjacent vertices has degree sum at least
$n+1$.

Under the independence number hypothesis, Dragani\'c, Munh\'a Correia
and Sudakov~\cite[Proposition~2.9 and Section~3.2]{DMS} proved that an $(n-1)$-cycle can retain any
specified edge of a given Hamilton cycle when $n>2k^2+2k$. Opening the cycle
at that edge, say $st$, gives a Hamilton path from $s$ to $t$. A vertex
$v\notin\{s,t\}$ can be omitted while retaining $st$ precisely when
$G-v$ still has a Hamilton path with these ends. This leads to a
stronger question. Given any Hamilton path from $s$ to $t$, how many
of its internal vertices can fail this test?

For distinct vertices $s,t$, put
\[
 B_{s,t}(G)=\{v\in V(G)\setminus\{s,t\}:
   G-v\text{ has no Hamilton path from }s\text{ to }t\}.
\]

\begin{theorem}\label{thm:path}
If $G$ has a Hamilton path from $s$ to $t$, then
\[
                 |B_{s,t}(G)|\le 48\cdot10^{112}\alpha(G)+1 .
\]
\end{theorem}

We prove Theorem~\ref{thm:path} in Section~\ref{sec:main}. We first
deduce the answer to Question~\ref{q:ks}.

\begin{corollary}\label{thm:cycle}
Let $G$ have $n\ge10^{114}\alpha(G)$ vertices and let $C$ be a Hamilton
cycle of $G$. For every edge $e$ of $C$ there is a cycle of length
$n-1$ in $G$ containing $e$.
\end{corollary}

\begin{proof}
Write $e=st$. Opening $C$ at $e$ gives a Hamilton path from $s$ to $t$.
Since $n-2>48\cdot10^{112}\alpha(G)+1$, Theorem~\ref{thm:path} supplies
a vertex $v\notin\{s,t\}$ for which $G-v$ has a Hamilton path from $s$
to $t$. Closing this path with $st$ gives the required cycle.
\end{proof}

The balanced complete bipartite example at the start shows that the
linear dependence on $\alpha(G)$ in Corollary~\ref{thm:cycle} is best
possible up to the constant factor.

There can also be linearly many exceptions for fixed ends, even in a
graph with an arbitrarily large clique. In a clique of order
$N\ge2r+2$, choose disjoint pairs $x_i,y_i$ for $1\le i\le r$. For
each $i$ add a vertex $u_i$ whose only neighbours are $x_i$ and $y_i$,
and choose $s,t$ among the unused clique vertices. A Hamilton path from
$s$ to $t$ can visit each triple $x_i,u_i,y_i$ in succession. Deleting
either neighbour of $u_i$ leaves it with degree one. Thus all $2r$ of
the vertices $x_i,y_i$ are exceptions, and $\alpha(G)=r+1$.

The two neighbours of each $u_i$ form a vertex cut. If
$\kappa(G)\ge\alpha(G)+2$, then for every $v\notin\{s,t\}$ we have
$\kappa(G-v)\ge\kappa(G)-1>\alpha(G-v)$. The Hamilton-connectedness
theorem of Chv\'atal and Erd\H{o}s~\cite[Theorem~3]{CE} gives a Hamilton
path with the required ends in every $G-v$. For the original question
of omitting just one vertex on a cycle, Amar, Fournier and
Germa~\cite{AFG} showed that even $\kappa(G)\ge\alpha(G)$ suffices
when $n\ge4$, except for $C_5$ and balanced complete bipartite graphs.
Under the same hypothesis and with these exceptions, Lou~\cite{Lou}
found cycles of every length from $4$ to $n$ in triangle-free graphs,
and Wei and Zhu~\cite{WZ} showed that any given edge can be kept at
each length. When the graph contains a triangle, a recent preprint
of Liu, Yang and Zeng~\cite{LYZ} gives pancyclicity for sufficiently
large $n$. Theorem~\ref{thm:path} starts with just a single Hamilton
path. The independence bound must supply enough new edges to bypass a vertex
and reconnect the path.

\medskip
\noindent\textbf{Notation.}
All graphs are finite and simple except for the auxiliary multigraphs
specified below. For $S\subseteq V(H)$, let $H[S]$ be the subgraph
induced by $S$ and write $H-S=H[V(H)\setminus S]$. The external
neighbourhood $N_H(S)$ consists of the vertices outside $S$ with a
neighbour in $S$. For a single vertex $v$, we write $H-v$ and $N_H(v)$.

For a set $M$ of unordered pairs of distinct vertices of $H$, let
$H+M$ be the graph on $V(H)$ with edge set $E(H)\cup M$. We write
$H+xy$ for $H+\{xy\}$ and $H+F$ for $H+E(F)$ when $F$ is a graph
on a subset of $V(H)$.
A prescribed matching $M$ may thus include nonedges of $H$. A cycle
in $H+M$ containing $M$ must traverse every pair in $M$, including
those already present as edges of $H$.

\medskip
\noindent\textbf{Plan of the proof.}
Mark disjoint intervals of four consecutive vertices on the Hamilton
path. If there are more than $k$ intervals, two of their first vertices
must be adjacent. Joining these vertices gives us a candidate for
deletion, but the path has been cut into pieces. To assemble them into
a single cycle before reopening it at the original ends, we use one
spanning tree to connect the parts and a second to make their degrees
even.

Inside a part, each path outside it can be represented by a temporary
edge between its attachment vertices. These edges form a matching.
A cycle through the matching allows each temporary edge to be replaced
by its path. To find such a cycle we use a construction from work on
Chv\'atal's question~\cite{Chvatal} about Hamilton cycles in highly
tough graphs. We adapt the construction of Chen, Folz and
Shan~\cite{CFS} to retain the prescribed matching. The factor theorem
of Enomoto, Jackson, Katerinis and Saito~\cite{EJKS} supplies a spanning
regular subgraph in each tough part, and Hall's theorem~\cite{Hall}
gives disjoint sets of possible attachment vertices for the path ends.

Section~\ref{sec:assembly} explains how to glue paths into a single
cycle. In Section~\ref{sec:matching} we prove that we can choose
representatives in a highly tough graph before the matching on them
is specified. We use this result to insert a prescribed linear forest
into a cycle. Section~\ref{sec:blocks} prepares the four-vertex
intervals and their attachment vertices. Section~\ref{sec:trees}
gives the two spanning trees and a way to join paths while keeping
marked ends separate. In Section~\ref{sec:main} we use these tools
to prove Theorem~\ref{thm:path}. Section~\ref{sec:end} discusses
repeated shortening and the number of exceptions.

\section{Preliminaries and path gluing}\label{sec:assembly}

\subsection{Freeing a vertex in a row}

Write the vertices of a Hamilton path $P$ in order from $s$ to $t$.
A \emph{row} $(a_i,b_i,c_i,d_i)$ consists of four consecutive vertices in
this order. If $a_ic_i$ is an edge, we can skip $b_i$ and continue along
$P$. The independence number gives us a different kind of edge. Among
more than $\alpha(G)$ disjoint rows there must be two, say $i$ and $j$,
for which $a_ia_j$ is an edge.

\begin{figure}[ht]
\centering
\setlength{\unitlength}{1pt}
\begin{picture}(360,91)
  \hseg{3}{67}{148}\hseg{3}{23}{148}
  \vertexat{23}{67}\vertexat{59}{67}\vertexat{95}{67}\vertexat{131}{67}
  \vertexat{23}{23}\vertexat{59}{23}\vertexat{95}{23}\vertexat{131}{23}
  \labelat{23}{79}{a_i}\labelat{59}{79}{b_i}\labelat{95}{79}{c_i}\labelat{131}{79}{d_i}
  \labelat{23}{11}{a_j}\labelat{59}{11}{b_j}\labelat{95}{11}{c_j}\labelat{131}{11}{d_j}
  \put(180,45){\makebox(0,0){$\Longrightarrow$}}
  \hseg{209}{67}{20}\hseg{209}{23}{20}
  \hseg{337}{67}{20}\hseg{337}{23}{20}
  \dashseg{301}{67}{7}\dashseg{301}{23}{7}
  {\color{linkblue}\vseg{228.65}{23}{44}}
  \vertexat{229}{67}\vertexat{265}{67}\vertexat{301}{67}\vertexat{337}{67}
  \vertexat{229}{23}\vertexat{301}{23}\vertexat{337}{23}
  \labelat{265}{23}{\times}
  \labelat{229}{79}{a_i}\labelat{265}{79}{b_i}\labelat{301}{79}{c_i}\labelat{337}{79}{d_i}
  \labelat{229}{11}{a_j}\labelat{265}{11}{b_j}\labelat{301}{11}{c_j}\labelat{337}{11}{d_j}
\end{picture}
\caption{After joining $a_i$ to $a_j$, we can leave out $b_j$ if we
can cover the remaining middle vertices, including $b_i$.
The dashed edges are possible attachments.}\label{fig:rows}
\end{figure}
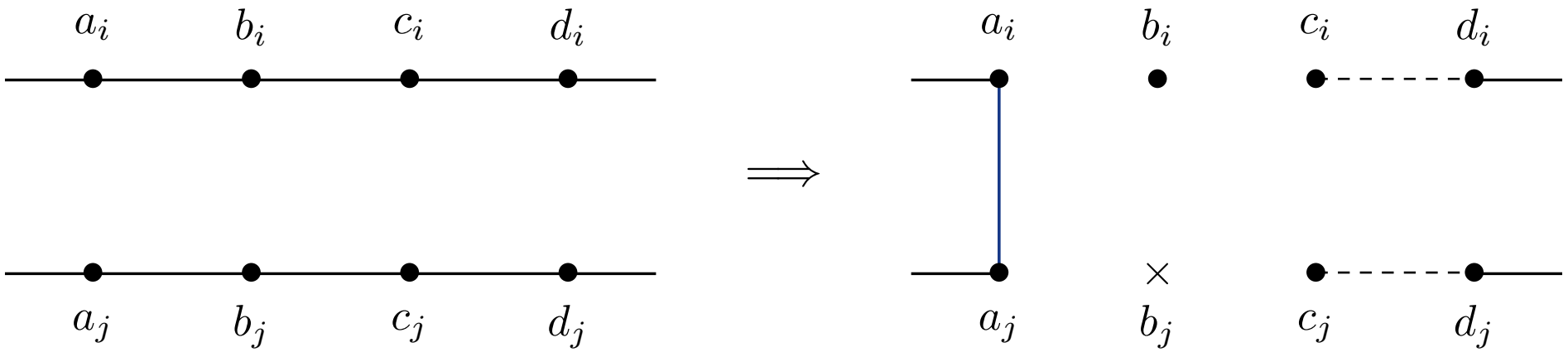

Close $P$ with the edge $ts$, adding it if necessary, and mark this edge
so that we can open the cycle there at the end. Set aside the two middle
vertices of each of these rows. The pieces of the cycle between successive
rows are paths, with $a_i$ and $a_j$ at ends of distinct paths. Joining these ends by $a_i a_j$ makes both vertices internal to one path (Figure~\ref{fig:rows}). The vertex $a_j$ already has its two edges on the new path, so we can now try to omit $b_j$.
We still have to cover $b_i,c_i,c_j$ and join all the pieces into one
cycle containing $ts$.

\subsection{Which pairs to prescribe}

In the full construction the middle vertices we set aside belong to
disjoint parts. Suppose the paths between the parts have already been
joined into a single cycle using temporary edges within the parts.
How can we replace the temporary edges in one part $H$ and cover all
its remaining vertices?

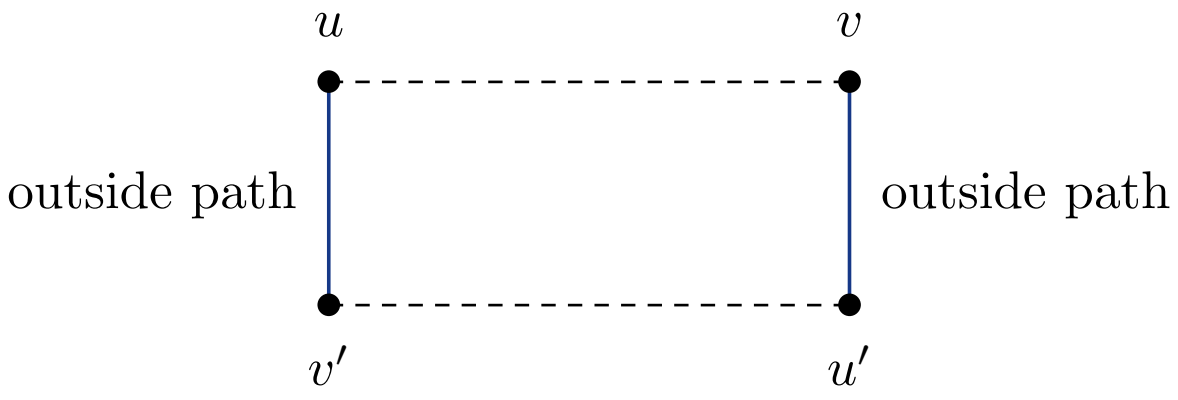
\begin{figure}[ht]
\centering
\setlength{\unitlength}{1pt}
\begin{picture}(238,80)
  \dashseg{69}{61}{20}\dashseg{69}{19}{20}
  {\color{linkblue}\vseg{68.65}{19}{42}\vseg{166.65}{19}{42}}
  \vertexat{69}{61}\vertexat{167}{61}\vertexat{69}{19}\vertexat{167}{19}
  \labelat{69}{72}{u}\labelat{167}{72}{v}
  \labelat{69}{8}{v'}\labelat{167}{8}{u'}
  \put(63,40){\makebox(0,0)[r]{\small outside path}}
  \put(173,40){\makebox(0,0)[l]{\small outside path}}
\end{picture}
\caption{Cutting the two dashed edges in $H$ exposes the pairs
$\{v,u'\}$ and $\{v',u\}$. Each solid segment represents a whole
path.}\label{fig:outside-pairs}
\end{figure}

For example, suppose the cycle enters $H$ twice, using temporary edges
$uv$ and $u'v'$ in that cyclic order and orientation. Cutting these edges
leaves a path from $v$ to $u'$ and another from $v'$ to $u$, both with
interiors outside $H$ (Figure~\ref{fig:outside-pairs}). Represent each
of these paths by the pair of its ends. If we can find a Hamilton cycle
of the required vertices in $H$ using the pairs $vu'$ and $v'u$ as
edges, we can expand these two edges back to their paths. The result is
one cycle. To see what could go wrong if we prescribed $uv$ and $u'v'$
instead, suppose that cutting these edges from the local Hamilton cycle
also left paths from $v$ to $u'$ and from $v'$ to $u$. Adding the two
outside paths would then close two separate cycles.

\begin{lemma}[Euler-tour gluing]\label{lem:glue}
Let $F$ be a graph and let $\HH$ be a nonempty family of pairwise
vertex-disjoint induced subgraphs. Let $\PP$ be a nonempty collection
of pairwise vertex-disjoint paths in $F$, each with two distinct ends in
$\bigcup_{H\in\HH}V(H)$ and at least one internal vertex. Their interiors
partition $V(F)\setminus\bigcup_{H\in\HH}V(H)$.
For $H\in\HH$, let $E_H$ be the set of path ends in $H$, and fix
$R_H\subseteq V(H)\setminus E_H$.

Form a multigraph $Q$ on $\HH$ with one edge for each path, between the
parts containing its ends. Suppose $Q$ is connected and every part has
positive even degree, counting a loop twice. Suppose also that for every
$H\in\HH$ and every perfect matching $M$ of the set $E_H$,
$(H-R_H)+M$ has a Hamilton cycle containing $M$. Then
$F-\bigcup_{H\in\HH}R_H$ has a Hamilton cycle containing every path
of $\PP$ as a subpath.
\end{lemma}

\begin{proof}
Traverse an Euler tour of $Q$, reading it cyclically. Follow the path
represented by each edge in the direction of traversal. At each visit
to a part, put a temporary edge from the end just reached to the start
of the next path, including the transition back to the first path.
Every path is used once, and every path end occurs in one transition.
Since the paths are vertex-disjoint and each transition uses distinct
ends, their cyclic concatenation is a single cycle. This also covers a tour consisting of
one loop. Its two ends in the original graph are distinct, and its path
has an internal vertex, so closing that path gives a cycle of length at
least three. We keep track of each temporary edge by its role in this
cycle, whether or not its ends were already adjacent in $F$.

Process the parts in any order. Before processing $H$, its vertices on
the current cycle are precisely $E_H$. Every one of them is incident on
the cycle with its temporary edge in $H$ and with the first edge of
its path in $\PP$. Remove all the temporary edges in $H$. There is at
least one such edge since $|E_H|=\deg_Q(H)>0$. Cutting the single
cycle leaves paths whose ends partition $E_H$ into pairs and whose
interiors lie outside $H$. Each has an internal vertex, since at each
of its ends it follows an original path out of $H$.

The pairs form a perfect matching $M$ of $E_H$. Take the Hamilton cycle
in $(H-R_H)+M$ supplied by the hypothesis and replace each matching edge
by the outside path it represents, also when the pair was already an
edge of $H$. These paths are disjoint and meet $H$ only at their ends.
Expanding them therefore gives a single cycle, now visiting precisely
$V(H)\setminus R_H$ inside $H$. It restores every original path and
every temporary edge in each part still to be processed. This proves
the assertion used at the start of the step for the next part.

At the last step all temporary edges have been replaced. The resulting
cycle uses edges of $F$, contains every path in $\PP$, and covers
exactly the vertices outside $\bigcup_{H\in\HH}R_H$.
\end{proof}

In the application, $F$ is obtained from $G$ by adding or marking $ts$.
The sets $R_H$ are empty except for the singleton consisting of the
vertex to be omitted. The marked edge lies on one of the paths in
$\PP$, so opening the resulting cycle at $ts$ gives a path in $G$ with
the original ends. It remains to construct the parts and paths so that
their multigraph is connected with even degrees and their ends admit
every prescribed matching required by the lemma.

\section{Prescribing a matching in a highly tough graph}\label{sec:matching}

Write $c(H)$ for the number of components of $H$. Recall that $H$ is \emph{$t$-tough} if
$|S|\ge t\,c(H-S)$ whenever $c(H-S)\ge2$. In particular, a complete
graph is $t$-tough for every $t$. Put
\[
                    t_0=10^{52},\qquad d=10^9.
\]

Suppose that we want to insert a collection of disjoint paths into
a cycle on a tough set $C$. We shall assign two vertices in $C$ to
each path, one adjacent to each end. If a Hamilton cycle on $C$ uses
the edge between every assigned pair, we can replace these edges by
the corresponding paths. We allow the pairs to be added as edges
when they are missing. The next lemma lets us choose the attachment
vertices before we specify how to pair them.

\subsection{Choosing representatives before the matching}

The representatives $w_i$ in the following lemma are chosen
simultaneously. Every subsequent pairing of any subset gives a
matching $J$ to which the conclusion applies, including pairs that
are nonedges of $G$. For a single prescribed edge, the construction
is due to Chen, Folz and Shan~\cite[proof of Theorem~1.2]{CFS}.
Throughout the paper we use the numbering in version~1 of~\cfs.

\begin{lemma}\label{lem:reps}
Let $G$ be a $t_0$-tough graph on at least three vertices and let
$e=z_1z_2\in E(G)$. Suppose that $P_1,\ldots,P_m$ are pairwise disjoint
subsets of $V(G)$ of size $d$ each. We can choose
\[
                  w_i\in P_i\setminus\{z_1,z_2\}
                         \qquad(1\le i\le m)
\]
so that, for every matching $J$ on a subset of $\{w_1,\ldots,w_m\}$,
the graph $G+J$ has a Hamilton cycle containing $e$ and all edges of $J$.
\end{lemma}

\begin{proof}
If $G$ is complete, choose the representatives arbitrarily, avoiding
$z_1,z_2$. We can put the pairs
of $J$ and the pair $z_1,z_2$ consecutively in a cyclic ordering, since
they are disjoint. Otherwise, deleting all but two nonadjacent vertices
shows that $|V(G)|\ge2t_0+2$. In particular $G$ and $e$ satisfy the
hypotheses of~\cite[Theorem~2.1]{CFS}.

\proofpart{1}{The path system we need}
We use the construction in the proof of that theorem. The changes
needed for a matching are confined to the choice of reserve lists
and the construction of a family of disjoint paths. In this proof,
\emph{Stage} refers to Section~4.3 of~\cfs{} and \emph{Step} to
Sections~2.2--2.5 of~\cfs. We use their notation locally.

The construction selects a set $S_0$ and disjoint sets called modules
outside $S_0$. Each module contains disjoint sets called cores. Fifteen
trees in $S_0$ are set aside for joining paths later. Write $S_0^*$ for
the vertices of $S_0$ left off these trees. There is a further set $L_0$
which contains the possible ends of a path system. Part~(5) of
\cite[Theorem~2.1]{CFS} supplies this system for any set $Y$ satisfying
\begin{equation}\label{eq:Y}
                     L_0\cup S_0^*\subseteq Y\subseteq V(G).
\end{equation}
The paths are disjoint and nontrivial. Their internal vertices are
precisely the vertices of $Y$ outside the cores. Their ends lie in
$L_0$ inside cores, with an even number in each module. One path
contains $e$. The freedom to choose $Y$ is needed because some vertices
will already have been used when this system is called for.

We retain parts~(1)--(4) of \cite[Theorem~2.1]{CFS} and strengthen
part~(5) by requiring the path system in $(G+J)[Y]$ to contain
$e$ and every edge of $J$. Two features of the construction determine
which vertices can serve as representatives. Its final tree has one
vertex for each module. An edge of this tree is represented by an
\emph{extended path} joining cores in its end modules. Alternate
edges of these paths will adjust the parity of the number of ends per
module. The construction also selects oriented edges from parents to
children to extend paths into the cores.

We will carry out Stages~1--9 with representatives
$w_i\in P_i\setminus\{z_1,z_2\}$ such that
$X=\{z_1,z_2,w_1,\ldots,w_m\}$ has the following properties.
\begin{enumerate}
\item $X\subseteq S_0^*$, so $X$ is available for every choice of $Y$
in~\eqref{eq:Y}.
\item Every extended path is disjoint from $X$.
\item No selected child arc has its head in $X$.
\end{enumerate}
All these choices must precede the specification of $J$.

\proofpart{2}{Reserve lists in $S_0$}
We first give each $P_i$ a reserve list and keep a representative
from that list free for a future matching edge. We follow the
stages of~\cite[Section~4.3]{CFS}. Recall that an \emph{ordinary}
family of lists in the sampling lemma has a prescribed minimum list
size and a finite upper bound on the list sizes. For every $r$, each
vertex belongs to at most $r^4$ lists of size $r$.

\medskip
\noindent\emph{The first sampling.}
Run Stage~1 without change. In Stage~2, keep the first family of lists
in the application of~\cite[Lemma~4.7]{CFS} and take the $P_i$ as its
previously empty second family. The sets $P_i$ are disjoint and have
size $10^9$, the required minimum for $p_0=0.0195$. They form an
ordinary family, and the bound on the union of parts through a vertex
concerns the first family alone. Thus the same parameters apply. As in
Stage~2 we include $X_0=\{z_1,z_2\}$ in $S_0$. We obtain
\begin{equation}\label{eq:Pi}
          |P_i\cap S_0|\ge 0.95p_0d>0.018d
                         \qquad(1\le i\le m).
\end{equation}
The extra lists $P_i$ have now served their purpose in the sampling.
All subsequent references in the construction to lists from Stage~2
use only the original first family. In particular, Stages~3 and~4
select the modules and cores as before.

\medskip
\noindent\emph{A little extra room in Hall's condition.}
Let $B_1$ be the set of vertices outside $S_0$ in no module. Stage~5
assigns to each $v\in B_1$ a set of $340$ neighbours in $S_0$, all these
sets being disjoint. We need to make a few more disjoint choices in
$S_0$. We check that the argument of Stage~5 gives
\begin{equation}\label{eq:extra}
           |N_G(Y)\cap S_0|\ge 340.1|Y|
                          \qquad(Y\subseteq B_1).
\end{equation}
We give the calculation, since replacing $340$ by $340.1$ will let us
make all the choices at once.

Use the constants of~\cfs,
\[
 f=2\cdot10^{33},\quad \gamma=3.4\cdot10^{-22},\quad
 b=\gamma f,\quad t_2=7.41\cdot10^{46},\quad
 \eta_1=(3.01t_2)^{-1}.
\]
Stage~1 assigns levels to the vertices. A vertex is saturated if it
occurs in $f$ of the lists assigned there. For a saturated vertex $v$,
the vertices whose lists contain $v$ form a set $S_v$ of $f$ neighbours,
and each vertex occurs in at most $b$ such sets. By Stage~2 at least
$p_0 f/2$ members of $S_v$ belong to $S_0$.

Suppose that a nonempty $Y\subseteq B_1$ violates~\eqref{eq:extra}.
Counting the members of $S_v\cap S_0$ for saturated $v\in Y$ shows that
the proportion of saturated vertices in $Y$ is less than
$2\cdot340.1\gamma/p_0<0.001$. Among the other vertices keep those on
even levels or those on odd levels, whichever gives more vertices.
At least $|Y|/2.003$ vertices remain.

Process the retained levels in decreasing order. From the vertices $X_i$
still present at level $i$, choose an independent set $I_i$ of size
at least $\eta_1|X_i|$, using~\cite[Claim~4.2]{CFS}. Delete its
neighbours on the remaining levels. Each chosen vertex deletes fewer
than $b$ vertices, by~\cite[(4.12)]{CFS}, since the remaining vertices
are unsaturated and at least two levels lower. Consequently
$I=\bigcup_i I_i$ is independent and
\[
 \frac{|Y|}{2.003}
 \le\sum_i (|X_i|+b|I_i|)
 \le (1/\eta_1+b)|I|\le3.011t_2|I|.
\]
The expansion guaranteed in Stage~2 gives
$|N_G(I)\cap S_0|\ge2055t_2|I|$. This contradicts our assumption on
$Y$, since $I\subseteq Y$ and
\[
                    2.003\cdot340.1\cdot3.011<2055.
\]
This proves~\eqref{eq:extra}.

\medskip
\noindent\emph{Choosing all the reserve lists.}
In the bipartite graph used for Hall's theorem in Stage~5, add a new
left vertex for each $P_i$, with neighbourhood $P_i\cap S_0$. A set of
$a$ vertices of $B_1$ and $a'$ new vertices has at least
\[
                 \max\{340.1a,\ 0.018d\,a'\}\ge340(a+a')
\]
neighbours, by~\eqref{eq:Pi},~\eqref{eq:extra} and the disjointness
of the $P_i$. The last inequality follows from
$340/340.1+340/(0.018d)<1$. Hall's theorem gives $340$ distinct
representatives for every left vertex with no representative used
twice. Thus each $v\in B_1$ has its original type of reserve list,
and each $P_i$ has a reserve list contained in $P_i\cap S_0$.
The new left vertices occur only in this application of Hall's theorem.
The other allocation in Stage~5, inside the modules, is unchanged.

\proofpart{3}{Choosing the representatives}
In Stage~6 the construction selects a subset $S'_0$ of $S_0$ and puts
\[
                 L=S'_0\setminus X_0,\qquad
                 B_0=S_0\setminus(S'_0\cup X_0).
\]
Use all the reserve lists in $S_0$, old and new, in the first family
for the choice of $S'_0$. These lists of size $340$ are disjoint, as
required in the special case $p=0.19$ of~\cite[Lemma~4.7]{CFS}.
As in Stage~6, partition each first-family list $U$ into
$\lceil |U|/11\rceil$ parts of size at most eleven. A vertex belongs to at most $2f_0$ of the other lists and
to at most one reserve list, where $f_0=10^9$. Thus the union of the
parts through it has size at most $1+10(2f_0+1)=20f_0+11$, as before.
Omitting the second sampling for $S'_0$, the upper bound in part~(2)
of that lemma gives, for each reserve list $U$,
\[
 |U\cap B_0|\ge 340-2\cdot0.19\cdot340-2\lceil340/11\rceil-2>145 .
\]
The final subtraction allows for $X_0$. The choice of the sets within
the modules in Stage~6 and all of Stage~7 are unchanged.

We recall how vertices are assigned \emph{children} in the construction.
A child is a neighbour selected for use as the head of a directed edge
from its parent. The choices are made so that no vertex is a child
twice. Every vertex outside the cores receives five children. The only
parents which choose children \emph{in} $S_0$ are those in $B_1$, and
they do so from their own reserve lists. In particular, vertices of
$S_0$ have their own children outside $S_0$, in the set called $A_0$
in Stage~7.

Stage~8 assigns vertices of $B_0$ to disjoint sets, including $B'_0$
for children of $B_1$, $U_0$ for the parity adjustment, and $U_{j,r}$
for the first fifteen trees. For every reserve list, fix $145$ entries
in $B_0$ and require at least five of them in $B'_0$. This additional
requirement for our new lists is covered by the same local lemma
calculation. Indeed, a vertex of $B_0$ is put into $B'_0$ with
probability $2/5$, independently for different vertices, so a given
list fails with probability at most
\[
                   \binom{145}{4}(3/5)^{141}<\exp(-51).
\]
The lists are disjoint, so each vertex is still tested at most
$124f_0+1$ times, with each test depending on at most $f_0$ vertices.
The local lemma parameters $\exp(-49)$ in Stage~8 therefore still
work, since $2f_0(124f_0+1)\exp(-49)<1$.

Let the vertices of $B_1$ take their five children as usual. For each
$P_i$ choose a single $w_i$ from the intersection of its reserve list
with $B'_0$. None of these vertices is a child, by disjointness of the
reserve lists. Also $w_i\notin X_0$. In Stage~9 the extra children
chosen for parity lie in $A'_0$ outside $S_0$, so still no child arc
enters any $w_i$.

For completeness, consider the two uses of trees in Stage~9. The
first fifteen trees use only $L$ and the sets $U_{j,r}$. Thus
$X_0\cup B'_0\subseteq S_0^*$. The last tree has one vertex per module.
Its edges are represented by disjoint \emph{extended paths}. Each
starts with a connecting path between two vertices of $U_0$ with
interior in $L$, extended at both ends by following preferred child
arcs until reaching cores. No vertex of $X_0\cup\{w_1,\ldots,w_m\}$
is in $U_0\cup L$ or is a child. Hence none lies on an extended path.
This verifies all three properties of $X$ in Part~1 without using
any information about $J$.

\proofpart{4}{Putting the matching on the paths}
Now fix any matching $J$ on a subset of the chosen representatives.
We can keep the data in parts~(1)--(4) of~\cite[Theorem~2.1]{CFS}
when we pass to $G+J$. Indeed, the factors, lists, chosen subgraphs
called patches and the fifteen trees can be retained. The only new edges
have both ends in $S_0^*$, so the induced graphs on the modules and
cores are unchanged. In particular the upper bound on the number of
edges in~\cite[(2.5)]{CFS} is unaffected.

Let $Y$ satisfy~\eqref{eq:Y}. We describe the modification of Stage~10
in detail. After breaking directed cycles of child arcs, Stage~9 leaves
two spare outgoing arcs at every vertex outside the cores, in addition
to its preferred arc. The spare arcs form an acyclic directed graph of
maximum indegree one. Their heads lie in $L_0\cup B'_0$, where
$B'_0\subseteq S_0^*$ is the set reserved in Stage~8 for children
in $S_0$. Hence a spare arc starting in $Y$ ends in $Y$. The
extended paths also lie in $Y$, since their connecting paths avoid
the first fifteen trees and the remaining vertices are children.
No spare arc enters an extended path, since its vertices are in
$U_0\cup L$ or have already been used as preferred children.

Start by taking \emph{all} edges of the matching $\{e\}\cup J$.
Their ends are outside the cores and off the extended paths, with no
child arc entering them. In particular no edge just taken is a spare
edge or an edge of an extended path. On each extended path take
alternate edges, starting with either the first or the second. Each
internal vertex of the path has now received one edge.

Process the vertices of $Y$ outside the cores in a topological order
of the spare arcs, with tails preceding heads. At each vertex add
enough outgoing spare arcs to give it degree two, treating selected
arcs as undirected edges. An end of $\{e\}\cup J$ needs one outgoing
arc, as does each internal vertex of an extended path. Every other
vertex under consideration has received at most one arc and needs one
or two. Thus two spare arcs always suffice. The vertices $w_i$ unused
by $J$ are included in this last case.

Every vertex in a core has degree at most one. Indeed, an end of an
extended path receives no spare arc, and any other core vertex receives
at most one. Every vertex outside the cores in $Y$ has a chosen outgoing
arc. Following such arcs must lead to a core, by acyclicity, and the
vertex reached there has degree one. Consequently no component meeting
the outside of the cores is a cycle. Nor can a cycle lie inside the
cores. The nontrivial components are therefore paths. All their ends
are children in cores, hence belong to $L_0$, as in Stage~10.

The number of modules with an odd number of path ends is even. Reversing
the choice of alternate edges on an extended path toggles the parity
in its two end modules. It preserves every internal degree, and we can
keep all chosen spare arcs. Root the last tree and work upwards, reversing
the choice on the parent edge whenever a nonroot module has an odd
number of ends. The root then has an even number as well. The argument
excluding cycles still applies, and all edges of $\{e\}\cup J$ have
been left untouched. This is exactly the strengthening of part~(5)
required in Part~1.

\proofpart{5}{Keeping the paths on a single cycle}
It remains to check that the rest of the proof in~\cfs{} keeps
\emph{every} prescribed edge. This matters because different edges of
$J$ may belong to different paths. The relevant property of Steps~3
and~4 is that they preserve the whole path system obtained at the start
of Step~3. We detail how this follows from those steps.

\medskip
\noindent\emph{The unused vertices.}
Carry out Steps~1 and~2 of~\cite[Sections~2.2 and~2.3]{CFS} using the
original graph. These steps prepare the switches and the paths that
will join them. At the start of Step~3, the remaining set $S$ contains
$A_f\cup B_f\cup C_f\cup L_0\cup S_0^*$, as established at the start
of~\cite[Section~2.4]{CFS}. In particular we can use
the path system of Part~4 with $Y=S$. All the ends of the resulting
paths lie in cores in $L_0$, and their numbers in individual modules
are even.

\medskip
\noindent\emph{Extending inside the modules.}
In Step~3 process the modules in turn. Before a module is treated,
the only vertices of the current linear forest in its cores are the
original ends there. At level one, add the uncovered vertices of $S$
in these cores as trivial paths. Join adjacent ends in these cores on
different paths until no such join is possible. At a higher
level, a path with both ends in the cores of the module is represented
by the prescribed edge between its ends. A path with just one end
there is represented by an edge to a new leaf of its own. The
prescriptions involve distinct vertices of $L_0$, disjoint from
$A_f\cup B_f\cup C_f$. For a module $D$ above level one we apply
\cite[Theorem~2.6]{CFS} once to the disjoint union of the graphs
$G[S\cap V]$ over all cores $V$ of $D$. This takes account of
conflicts between ends in different cores of $D$.
The hypotheses concerning the cores and factors are unchanged,
as is the conflict relation on $C_f$ from Step~1. The theorem keeps every
prescribed edge and every edge to a new leaf. Restore the paths they
represent and keep every path with neither end in the cores of the
current module. This restores every old edge. All new joins are
within the module, so the parity of its number of ends is unchanged.
In particular all edges of $\{e\}\cup J$ survive the whole of Step~3.

\medskip
\noindent\emph{Joining the paths.}
In Step~4 the paths from Step~3 are extended at their ends. The paths
rearranged to do this are the ones prepared separately in Step~1.
In each module above level one the ends now lie in $C_f$, are
pairwise nonconflicting and are even in number. Thus we can apply
\cite[Theorem~2.3(2)]{CFS} to activate the strands and match the
new ends.

At level one, consider a one-vertex path consisting of $x$.
In the auxiliary graph of~\cite[Section~2.5, Lemma~2.7]{CFS}, its two
end incidences are represented by distinct vertices $x_1$ and $x_2$.
Each is joined to two candidate roots adjacent to $x$ in the original
graph, with disjoint pairs of candidates for all end incidences.
The perfect matching pairs $x_1$ and $x_2$ with distinct roots
$r_1$ and $r_2$, respectively. Replacing both representatives by $x$
turns the two matched edges into the path $r_1 x r_2$, with $x$ as its
internal vertex.

The resulting paths pair the roots. Append the access paths at both
ends to reach the switch terminals. These paths have a root as an
internal vertex, and the exit paths prepared in Step~2 also have
nonempty interiors. The latter still give a connected spanning subgraph
on the switches. Every terminal is used once and the path interiors
partition the vertices off the switches, as in Step~4. Thus~\cite[Lemma~2.8]{CFS} joins
these paths into one Hamilton cycle by choosing edges within the
switches. It keeps every path between terminals, hence every edge of
$\{e\}\cup J$.
\end{proof}

\subsection{Inserting a prescribed linear forest}

A \emph{linear forest} is a disjoint union of paths, possibly including
isolated vertices. We now use Lemma~\ref{lem:reps} to insert such a
forest into a cycle through a tough set $C$. In our application the
forest consists of a matching and the isolated vertices it misses.
We state the result for paths since their internal vertices play no
role in the expansion condition. Independence is tested in $H$ before
the prescribed edges are added.

\begin{lemma}\label{lem:forest}
Let $H$ be a graph with vertex set partitioned into $C$ and $B$, where
$|C|\ge3$ and $H[C]$ is $t_0$-tough. Let $F$ be a prescribed linear
forest on $B$ and let $E=\{v\in B:d_F(v)\le1\}$. Suppose that
\begin{equation}\label{eq:expand}
 |N_H(I)\cap C|\ge 2d|I| \qquad
          \text{for every independent set $I$ of $H[E]$}.
\end{equation}
Then $H+F$ has a Hamilton cycle containing every edge of $F$. We may
also require the cycle to contain any one given edge of $H[C]$.
\end{lemma}

\begin{proof}
Fix the edge we wish to keep in $H[C]$, choosing one arbitrarily if none
is prescribed. Such an edge exists since $H[C]$ is connected and
$|C|\ge3$. Start with $F$. As long as some edge of $H[B]$ joins ends
of two different paths, join them using this edge. Call the final
collection of paths $\PP$. Its ends all belong to $E$, and ends of
distinct paths in $\PP$ are nonadjacent in $H$.

Give each path two end incidences, so that a one-vertex path has two
incidences at the same vertex. If $\mathcal S$ is any set of incidences,
choose one from each path it meets. Their vertices form an independent
set in $H[E]$ of size at least $|\mathcal S|/2$. By~\eqref{eq:expand},
the incidences in $\mathcal S$ together have at least $d|\mathcal S|$
neighbours in $C$. Hall's theorem~\cite{Hall}, applied with $d$ copies of each
incidence, gives disjoint lists of $d$ neighbours in $C$, one list
per incidence.

Use Lemma~\ref{lem:reps} in $H[C]$ with these lists. Pair the chosen
representatives corresponding to the two ends of each path in $\PP$.
This gives a matching, even for the one-vertex paths. On the resulting
Hamilton cycle in $H[C]$ with these pairs added, replace each pair by
the path it represents, together with the two edges to its representatives.
Every vertex of $B$ is used once, all edges of $F$ are retained, and
the chosen edge in $H[C]$ is untouched.
\end{proof}

\section{Preparing the rows for deletion and reattachment}\label{sec:blocks}

We retain $t_0=10^{52}$ and $d=10^9$ from Section~\ref{sec:matching}.
For the rest of the proof put
\[
 T=10^{112},\qquad K=10^6,\qquad h=10^8.
\]
There is considerable room in these choices. We make no attempt to
optimise the constants.

Let $P=(v_1,\ldots,v_n)$ be a Hamilton path of $G$, where $v_1=s$
and $v_n=t$, and put $k=\alpha(G)$. Recall that a row
$(a_i,b_i,c_i,d_i)$ consists of four consecutive vertices of $P$ in
order from $s$ to $t$. We shall use some of the rows, leaving
the others intact on $P$. For any collection of pairwise disjoint
rows under consideration write
\[
 U=\bigcup_i\{a_i,d_i\},\qquad W=\bigcup_i\{b_i,c_i\},\qquad
 w(a_i)=b_i,\quad w(d_i)=c_i.
\]
Thus $w$ is a bijection from the outer vertices $U$ to the middle
vertices $W$. We call the vertices $a_i$ the first column, and use
similar terminology for the other three columns.

We need the same rows to serve two purposes. Inside each middle
part $H$ we must be able to insert all its remaining vertices into
a cycle once the outside paths have been paired. In the outer columns
we must find alternative neighbours for the ends whose usual
attachments we reserve. The next lemma divides the middle vertices
into parts. Each part $H$ has a set $D_H$ which we initially keep
free of attachments. Later we may release a few vertices from $D_H$.
We use $H$ both for a part and for the graph it induces, writing
$V(H)$ for its vertex set.

\begin{lemma}\label{lem:prepare}
Let $(a_i,b_i,c_i,d_i)$, $1\le i\le m$, be pairwise disjoint rows
of $P$ with $m>12Tk$. We can retain at least $m-12Tk$ rows with
the following properties, where $U,W,w$ refer to the retained rows.
There is a partition $\HH$ of their middle vertices into parts of
order greater than $T$, with $b_i$ and $c_i$ in the same part for
each retained row. There are sets
$D_H\subseteq V(H)$, $H\in\HH$, such that, on putting
\[
 D=\bigcup_{H\in\HH}D_H,\qquad X=w^{-1}(D),
\]
the following hold.
\begin{enumerate}
\item[\rm (i)] Each $D_H$ contains at least $0.0095|V(H)|$ vertices in
the second column.
\item[\rm (ii)] For each $x\in X$ there is a set $Y_x\subseteq U\setminus X$
of twenty neighbours of $x$ in its own column. The sets $Y_x$ are
pairwise disjoint.
\item[\rm (iii)] For any $H\in\HH$, let $Z_H\subseteq D_H$ have size at
most $h$, and put $C_H=D_H\setminus Z_H$. For any
$R\subseteq V(H)\setminus C_H$ and any prescribed matching $M$ on a
subset of $V(H)\setminus(C_H\cup R)$, the graph $(H-R)+M$ has a Hamilton
cycle containing every edge of $M$.
\end{enumerate}
\end{lemma}

\begin{proof}
We first divide all three column graphs into large tough parts.
We then sample the reserved sets in the middle parts, controlling
at the same time the neighbourhoods in the outer columns.

\proofpart{1}{Finding large tough parts in the three column graphs}
We use the splitting argument of~\cite[Claim~4.2]{CFS} in three graphs
at once. These are the graphs induced by the first column, the fourth
column and the two middle columns together. For this argument it is
enough that each individual column has independence number at most $k$.
Thus we use the bounds $k,k,2k$, respectively. Start with one part in
each graph. Whenever we discard a row, remove its four vertices from
their current parts in all three graphs. Repeat either of the following
operations whenever possible.
\begin{enumerate}
\item[\rm (a)] If a nonempty part has at most $T$ vertices, discard all
rows meeting it.
\item[\rm (b)] If a part of order greater than $T$ induces a graph $H$
which is not $T$-tough, choose $S\subseteq V(H)$ with
$q=c(H-S)\ge2$ and $|S|<Tq$. Replace the part by the $q$ components
of $H-S$, and then discard all rows meeting $S$.
\end{enumerate}

In (b) we record each component before discarding rows. Indeed, removing
the mate of a middle vertex in $S$ could empty a component immediately.
Each surviving pair $b_i,c_i$ stays together since $b_ic_i$ is an edge.
The process terminates, as a step discarding no row increases the number
of nonempty parts.

Fix one of the three graphs. Its successive splits form a rooted tree,
with $q$ children for a split into $q$ components. Shrinking a part when
rows are discarded creates no branching. Count a part which becomes empty
as a leaf, keeping its last nonempty vertex set for this count. If there
are $p$ leaves, taking one vertex from each gives an independent set in
the original graph. Indeed, two such vertices belonged to different
components at the first split separating their leaves. This argument
also covers a leaf which disappeared at the very split that created it.

Charge each discarded row to the graph in which the operation was
performed. A split costs at most $|S|$ rows, even when a discarded row
has two vertices in the graph. Since $\sum(q-1)=p-1$, the number of
rows charged to this graph is at most
\[
                Tp+T\sum q\le Tp+2T(p-1)\le3Tp,
\]
where the sums are over the splits. Hence at most $3T(k+k+2k)=12Tk$
rows have been discarded. Every remaining part has order greater than
$T$ and induces a $T$-tough graph. Denote the parts of the middle
columns by $\HH$ and use $U,W,w$ for the retained rows as before.

\proofpart{2}{Reserving middle vertices while controlling the outer columns}
For each $H\in\HH$ we want a small set $D_H$ inducing a highly tough
graph. We also need its inverse image under $w$ to be sparse in the
neighbourhoods of the outer vertices. These are conditions on different
graphs. To meet them at once we transfer the neighbourhoods of the outer
vertices to sets of middle vertices before sampling.

A $d$-factor is a spanning $d$-regular subgraph. By the factor theorem
of Enomoto, Jackson, Katerinis and Saito~\cite{EJKS}, a $d$-tough graph
of order at least $d+1$ has a $d$-factor if $d$ times its order is even.
As $T\ge d$ and $d$ is even, choose a $d$-factor in each part of all
three graphs. Write $F_U$ for their union on the outer columns and $F_W$
for their union on the middle columns. In particular every edge of $F_U$
has both ends in the same column.

We apply the simultaneous version of the sampling lemma of Chen, Folz
and Shan~\cite[Lemma~4.7(1),(2)]{CFS} to the disjoint graphs $H\in\HH$.
For clarity, we give the parameters and list requirements of the
application. We omit the second sampling in that lemma, since we do
not require its part~(3). With $k_*$ denoting the parameter called $k$
there, take
\[
 k_*=10^7,\quad p=0.02,\quad \tau=t_0+h,\quad
 \rho=2d+h,\quad d_1=d,\quad d_2=2d^2 .
\]
The first family of lists consists of
\begin{equation}\label{eq:lists}
          N_{F_W}(v)\quad(v\in W),\qquad
          w(N_{F_U}(u))\quad(u\in U).
\end{equation}
The second family consists of the sets $B_H$ of second-column vertices
of $H$, one for each $H\in\HH$. In particular the lists
$w(N_{F_U}(u))$ may meet several parts. The last assertion of the
sampling lemma allows exactly this, with list sizes and intersections
measured in the union.

For this value of $p$ the minimum list size is $10^9$. Both families
are ordinary. All the lists in~\eqref{eq:lists} have size $d$.
A vertex occurs in $d$ lists of each type, so it belongs to at most
$2d\le d^4$ lists of size $d$.
The second family consists of disjoint lists of size $|V(H)|/2\ge d$,
since the two middle vertices of each row remain together. For the
partition required on each first-family list use just one part. The
union of the parts through a vertex has size at most $2d^2=d_2$.

It remains to check the toughness and expansion requirements. In the
notation of the sampling lemma set
\[
 s_*=\lceil4.1\tau\rceil,\qquad m_*=100s_*,\qquad
 g=\left\lceil\frac{1.075}{p}
   \max\{10^3 k_*^3,\rho,2m_*(s_*+1)\}\right\rceil .
\]
Since $s_*<4.11\cdot10^{52}$ and $g<1.83\cdot10^{109}$, we have
\[
 \frac{25s_*}{6}(2+d_2+3/p)<4\cdot10^{71}<T,
 \qquad 1.04g<T.
\]
For every independent set $I$ of $H$ we have $|N_H(I)|\ge T|I|$.
For $|I|\ge2$ this follows by deleting $N_H(I)$, which leaves each
vertex of $I$ isolated. For a singleton, its neighbourhood is either
a cut or has size $|V(H)|-1\ge T$. This verifies both requirements.

The lemma now gives $D_H\subseteq V(H)$ for each $H\in\HH$ such that
$H[D_H]$ is $\tau$-tough and
\begin{equation}\label{eq:sampleexp}
 |N_H(I)\cap D_H|\ge\rho|I|
       \qquad\text{for every independent set $I$ of $H$}.
\end{equation}
Writing $D=\bigcup_H D_H$, the bounds for each list $Q$
in~\eqref{eq:lists} are
\begin{equation}\label{eq:listbounds}
 0.019d=0.95pd\le |Q\cap D|\le 1.05pd+2=0.021d+2.
\end{equation}
The lower bound on the second family gives
\[
              |B_H\cap D_H|\ge0.95p|B_H|=0.0095|V(H)|,
\]
as required in Lemma~\ref{lem:prepare}(i).

\proofpart{3}{Assigning alternative neighbours and verifying the core}
We verify the two properties still needed in Lemma~\ref{lem:prepare}.
First consider the outer vertices $X=w^{-1}(D)$ whose usual
attachments lie in the reserved sets. By~\eqref{eq:listbounds}, every vertex of $U$ has
at most $0.023d$ neighbours in $X$ in the graph $F_U$. If $S\subseteq X$
and $R=N_{F_U}(S)\setminus X$, counting the edges between $S$ and $R$
gives
\[
                0.977d|S|\le e_{F_U}(S,R)\le0.023d|R|.
\]
In particular $|R|\ge20|S|$. Applying Hall's theorem~\cite{Hall} with
twenty copies of each member of $X$ gives the disjoint sets $Y_x$
of Lemma~\ref{lem:prepare}(ii).

It remains to show that the middle part can accommodate the eventual
pairing of outside paths, even after some reserved vertices are released.
Choose any $Z_H\subseteq D_H$ with $|Z_H|\le h$, and put
$C_H=D_H\setminus Z_H$. This set has at least three vertices by (i).
If deleting $S$ from $H[C_H]$ leaves $r\ge2$ components, then
\[
              |S|\ge\tau r-|Z_H|\ge t_0r .
\]
Moreover, for every nonempty independent set $I$ in $H$,
\eqref{eq:sampleexp} gives
\[
              |N_H(I)\cap C_H|\ge \rho|I|-h\ge2d|I|.
\]
Both facts remain valid for the application to $H-R$ when
$R\subseteq V(H)\setminus C_H$, since the entire set $C_H$ is kept.
Apply Lemma~\ref{lem:forest} with $C=C_H$ and with the prescribed
matching on the remaining vertices outside $C_H$, adding the unused
vertices there as isolated vertices. This gives the cycle required
in~(iii).
\end{proof}

In Lemma~\ref{lem:prepare}(iii), $Z_H$ is the set of vertices we
release, and $R$ is the set we delete. We choose all the sets $Y_x$
before deciding which vertices to release. In Lemma~\ref{lem:glue},
the ends of the paths outside $H$ will determine the prescribed
matching. This is why (iii) has to hold for every matching after
$Z_H$ and $R$ have been chosen.

\section{Selecting and joining paths}\label{sec:trees}

\subsection{Two spanning trees for connectivity and parity}

Fix a collection of rows retained by Lemma~\ref{lem:prepare}, together
with the partition $\HH$ and the sets $D_H,X,Y_x$ given there.
In particular, the sets $Y_x$ are pairwise disjoint, avoid $X$ and
each consist of twenty neighbours of $x$ in its own column.

For $u\in U$, denote by $\lambda(u)$ the part containing $w(u)$.
We call $\lambda(u)$ the \emph{label} of $u$. Note that
$\lambda(a_i)=\lambda(d_i)$. Form a directed multigraph on $\HH$ by
putting in an arc
\[
  \lambda(x)\longrightarrow\lambda(y)
     \qquad\text{for each }x\in X,\ y\in Y_x.
\]
We name the arc $(x,y)$ to distinguish it from other arcs with the same
labels. Write $\partial^+(J)$ for the set of arcs leaving a set $J$ of
labels, and $U_J=\{u\in U:\lambda(u)\in J\}$.

Each arc $(x,y)$ records the option of joining two outer ends by
the edge $xy$. We shall choose two spanning trees on a set $J$ of
labels. The first tree will allow us to connect the parts in $J$,
and the second will allow us to correct the degree parities. To
make these choices independently we must control which ends are
selected in both trees together. Bounding the outdegree at each
label limits the number of vertices that must be released in its
part. Excluding conflicting arcs keeps the chosen ends on distinct
outside paths and leaves enough neighbours for the other joins.

\begin{lemma}\label{lem:trees}
Let $J$ be an inclusion-minimal nonempty subset of $\HH$ with
$|\partial^+(J)|<K$. Suppose that $U_J$ is paired in such a way that
each pair meets both outer columns. Denote the other member of the pair
containing $u$ by $\bar u$.

Among the arcs with both labels in $J$ we can choose two disjoint sets
$T_1,T_2$ which, on ignoring directions, are spanning trees on $J$.
Mark $x$ and $y$ for each chosen arc $(x,y)$, and let $V_*$ be the set
of marked vertices. The following properties hold.
\begin{enumerate}
\item[\rm (i)] At most $K$ chosen arcs have any one label as their tail,
counting the two trees together.
\item[\rm (ii)] All the marked vertices, counted with multiplicity,
belong to distinct pairs.
\item[\rm (iii)] For every $x\in X$, at most two vertices $y\in Y_x\cap U_J$
satisfy $\bar y\in V_*$.
\end{enumerate}
\end{lemma}

\begin{proof}
If $|J|=1$, take both trees to have no edges. We may therefore
assume that $|J|\ge2$.

\proofpart{1}{Bounding the outdegrees and preserving the cuts}
Ignore loops and add a new vertex $r$. Keep
the arcs inside $J$ and redirect all arcs leaving $J$ to $r$. Add arcs
from a fixed vertex of $J$ to $r$ until exactly $K$ arcs enter $r$.
For a nonempty set $S\subseteq J$ let $d^+(S)$ be the number of arcs
leaving $S$ in this new directed multigraph. We have
\[
                         d^+(S)\ge K
                       \qquad(\varnothing\ne S\subseteq J).
\]
For a proper subset this follows from the minimality of $J$, and for
$J$ itself it follows from the construction.

Pass to an inclusion-minimal set of arcs satisfying these inequalities.
Call a nonempty $S\subseteq J$ \emph{tight} if $d^+(S)=K$. Every
remaining arc $v\to u$ leaves some tight set, since otherwise we could
discard it. Two tight sets $S_1,S_2$ containing $v$ have tight
intersection. Indeed, counting the contribution of each arc gives
\[
 2K=d^+(S_1)+d^+(S_2)
 \ge d^+(S_1\cap S_2)+d^+(S_1\cup S_2)\ge 2K.
\]
Choose one such tight set for each arc leaving $v$ and take their
intersection. It contains $v$ and none of its outneighbours, so at most
$K$ arcs leave $v$.

Delete $r$ and denote the remaining arc set by $E_0$. Exactly $K$ arcs
entered $r$, since the inequality for $J$ required all of them.
Summing the inequalities for the classes of any partition of $J$ into
$q$ nonempty sets, we see that at least
\begin{equation}\label{eq:cuts}
                              K(q-1)
\end{equation}
arcs of $E_0$ go between classes. In particular the underlying multigraph
is connected, and deleting $b$ edges from it gives at most $1+b/K$
components. For the latter assertion, take the components after the
deletion as the classes of the partition.

\proofpart{2}{Selecting both trees without conflicts}
Inequality~\eqref{eq:cuts} will let us discard edges that would
interfere with selected joins. We encode these restrictions by declaring
pairs of edges to be in conflict.
We use the following consequence of the spanning forest lemma of Chen,
Folz and Shan~\cite[Lemma~3.6]{CFS}. If, for any $\ell$ conflicts in
a multigraph, removing the edges involved and all edges in conflict
with them creates at most $\ell$ additional components, we can choose
a spanning tree in each component with no conflict among all the chosen
edges.

For $a=(x,y)\in E_0$ put $P_a=\{x,y\}$, and write
$\overline{B}=\{\bar u:u\in B\}$ for $B\subseteq U_J$. The members
of $P_a$ are in the same column, so they belong to different pairs.
Declare distinct arcs $a,b$ to conflict if either of the following holds.
\begin{enumerate}
\item[\rm (a)] Some pair meets both $P_a$ and $P_b$, possibly at the
same vertex.
\item[\rm (b)] For some $u\in X$, the set $Y_u$ meets both
$\overline{P_a}$ and $\overline{P_b}$.
\end{enumerate}
Each outer vertex is used by at most twenty arcs. For (a), an arc
conflicting with $a$ has to use a member of $P_a\cup\overline{P_a}$.
For (b), at most two sets $Y_u$ meet $\overline{P_a}$, and the other
arc must use the mate of a member of one of these sets. Thus each arc
conflicts with at most
\[
                       4\cdot20+2\cdot20^2=880
\]
other arcs.

To choose both trees at once, take two disjoint copies of the
undirected multigraph with edge set $E_0$. Put a conflict between the two copies of each edge and between
any copies of conflicting edges. Each edge together with its conflicting
edges now accounts for at most $2(880+1)=1762$ edges. For $\ell$
conflicts, the deletion in the spanning forest lemma removes at most
$3524\ell$ edges across the two copies. By~\eqref{eq:cuts} this increases
the total number of components by at most $3524\ell/K\le\ell$.

The lemma gives two spanning trees with no conflict. Together they use
each arc at most once, so the bound on outdegrees gives
Lemma~\ref{lem:trees}(i). Rule (a) gives (ii). By (b), for each $u$
at most one chosen arc has an end whose mate lies in $Y_u$. That arc
has only two ends, giving (iii).
\end{proof}

The pairing in Lemma~\ref{lem:trees} may depend on $J$. A row we
decide to leave alone can change the pairing on the other rows.

\subsection{Joining many paths at once}

We next join paths by edges between ends in the same column. The
marked ends must remain on separate paths so that both choices for
each tree arc will still be available.

\begin{lemma}\label{lem:join}
Let $\mathcal R$ be a family of pairwise vertex-disjoint nontrivial
paths in a graph $F$. Call these the outside paths and let $U'$ be
the set of their ends. Suppose that $U'$ is partitioned into two
columns so that each path has one end in each column. For $u\in U'$
write $\bar u$ for the other end of its path.
Let $V_*\subseteq U'$ be a set of marked ends, at most one on each
path, and let $A\subseteq U'\setminus V_*$.

For each $x\in A$, let $Y_x\subseteq U'\setminus(A\cup V_*)$ consist
of twenty neighbours of $x$ in its own column. Suppose that the sets
$Y_x$ are pairwise disjoint and that, for each $x\in A$, at most two
vertices $y\in Y_x$ satisfy $\bar y\in V_*$.

Then we can choose $y(x)\in Y_x$ for every $x\in A$ so that adding
all edges $xy(x)$ to the outside paths gives a family of pairwise
vertex-disjoint paths. Every marked vertex remains an end, and each
resulting path contains at most one marked vertex.
\end{lemma}

\begin{proof}
First discard $y\in Y_x$ if $\bar y$ is marked. At least eighteen
choices remain in each set by hypothesis. We claim that
we can keep at least nine choices in each set without keeping both ends
of any outside path.

Indeed, make a multigraph with one vertex for each of the sets of
remaining choices. For each outside path with both ends still among the
choices, insert an edge between the sets containing them. There are no
loops, since the ends of a path are in different columns. We can orient
the edges so that each vertex of degree $r$ has indegree at least
$\lfloor r/2\rfloor$. To do so, pair the odd-degree vertices in each
component, add an edge for each pair, orient an Euler tour and remove
the added edges. For each oriented edge keep the choice at its head,
and keep all choices that gave rise to no edge. A set of size $b\ge18$
loses at most $\lceil b/2\rceil$ choices, as claimed. Write $Y'_x$ for
the resulting set.

For each $x\in A$ and $y\in Y'_x$, consider taking the edge $xy$ and
then following the outside path from $y$ to $\bar y$. If $\bar y\in A$,
draw an arrow from $x$ to $\bar y$. Otherwise call this choice an
\emph{exit}. At an exit, $\bar y$ is unmarked and belongs neither to
$A$ nor to any $Y'_u$. Each vertex of the directed graph on $A$ has
indegree at most one, since its mate belongs to at most one set $Y'_x$.

Every vertex can reach an exit. Otherwise the nonempty set $S$ of
vertices which cannot do so sends at least $9|S|$ arrows into itself,
whereas the sum of the indegrees in $S$ is at most $|S|$. Whenever an
exit is available, choose one. At every other vertex choose an arrow
which reduces the distance to a vertex with an exit. The chosen arrows
therefore contain no directed cycle.

The edges $xy(x)$ form a matching disjoint from $V_*$. They join
ends in the same column, so none is an edge of an outside path.
The resulting graph has maximum degree two, and every marked vertex
still has degree one. If a cycle formed, we could traverse
one of its new edges from $x$ to $y(x)$ and follow the outside path to
$\overline{y(x)}$. We cannot have reached an exit, so we must be at
another member of $A$. Continuing gives a directed cycle of chosen
arrows, a contradiction.

Finally start at a marked vertex. Its mate is unmarked and cannot be
a chosen $y(x)$, by our first deletion. If the path continues, we are
at a vertex of $A$ and follow chosen arrows until we reach an unmarked
exit. Thus no two marked vertices end up on the same path.
\end{proof}

\section{Proof of Theorem~\ref{thm:path}}\label{sec:main}

Let $P=(v_1,\ldots,v_n)$ be a Hamilton path of $G$ from $s$ to $t$
and put $k=\alpha(G)$. We use the constants $T,K,h$ and the notation
for rows from Section~\ref{sec:blocks}. We first show that among
sufficiently many disjoint rows we can omit the second vertex of
one of them. Grouping the possible positions of a deleted vertex
modulo four will then give Theorem~\ref{thm:path}.

\begin{proposition}\label{prop:rows}
Suppose that $(a_i,b_i,c_i,d_i)$, $1\le i\le m$, are pairwise disjoint
rows of $P$ and that $m>12Tk$. Then for some $i$ there is a Hamilton
path from $s$ to $t$ in $G-b_i$.
\end{proposition}

\begin{proof}
We cut the path at selected rows and join the pieces in such a way
that Lemma~\ref{lem:glue} will give a single cycle through the marked
edge $ts$, missing exactly one second-column vertex.

\proofpart{1}{Cutting the path and reserving its attachments}
Apply Lemma~\ref{lem:prepare}. Since $m>12Tk$, at least one row
remains. On the resulting family $\HH$ of parts, form the directed
multigraph of Section~\ref{sec:trees}. Choose an inclusion-minimal
nonempty $J\subseteq\HH$ with $|\partial^+(J)|<K$, as in
Lemma~\ref{lem:trees}. Such a set exists since no arc leaves $\HH$.
We use precisely the retained rows whose label belongs to $J$.
Close $P$ by the marked edge $ts$, adding this edge if necessary. In
each row we use, remove $b_i,c_i$ from the resulting cycle, together with
the three edges of the row. We are left with a collection of disjoint
paths which we call the \emph{outside paths}. Each runs from the last
vertex of one row to the first vertex of the next row we use, in cyclic
order. Consecutive rows give a path of one edge. The edge $ts$ belongs
to an outside path, even if $s$ or $t$ lies in one of the rows we use.

The outside paths pair the vertices of $U_J$ as required in
Lemma~\ref{lem:trees}. Choose $T_1,T_2$ and mark their ends as in the
lemma. We now decide which vertices to release. Let
\[
 E=\{x\in X\cap U_J:Y_x\not\subseteq U_J\},\qquad
 L=\{x:(x,y)\in T_1\cup T_2\text{ for some }y\}.
\]
Each member of $E$ accounts for at least one arc leaving $J$, so
$|E|<K$. For $H\in J$ take
\[
 Z_H= w(E\cup L)\cap D_H,\qquad C_H=D_H\setminus Z_H.
\]
By Lemma~\ref{lem:trees}(i), $|Z_H|<2K<h$. A vertex of $H$ outside
$C_H$ will be called \emph{available}. It can be used to attach a path,
or it can be omitted, under the conditions of Lemma~\ref{lem:prepare}(iii).

An end $u$ of an outside path can be joined to $w(u)$ unless we have
reserved $w(u)$ in $C_{\lambda(u)}$. The ends for which this happens
are exactly
\[
 A=(X\cap U_J)\setminus(E\cup L).
\]

\proofpart{2}{Joining the outside paths}
We check the hypotheses of Lemma~\ref{lem:join} in $G+st$ with
$U'=U_J$ and the first and fourth columns. Each outside path has
one end in each column and, by Lemma~\ref{lem:trees}(ii), at most one
marked end. For each chosen arc $(x,y)$ the marked vertex $x$
lies in $L$ and $y$ lies outside $X$, so $A\cap V_*=\varnothing$.

For each $x\in A$ all twenty choices in $Y_x$ belong to $U_J$ since
$x\notin E$. By Lemma~\ref{lem:prepare}(ii), these sets consist of
neighbours in the same column, are pairwise disjoint and avoid $X$.
They also avoid every marked vertex outside $X$, since each such
vertex belongs to $Y_u$ for some $u\in L$ and $A\cap L=\varnothing$.
By Lemma~\ref{lem:trees}(iii), at most two choices in each $Y_x$
have a marked mate. Thus Lemma~\ref{lem:join} gives edges $xy(x)$
for $x\in A$ whose addition leaves the marked vertices as ends of
distinct paths. All $x\in A$ and all chosen $y(x)$ are now internal
vertices.

\proofpart{3}{Connecting the parts}
Every end $u$ of a path obtained in Part~2 can now be
joined to the available vertex $w(u)$, since all members of $A$ are
internal vertices. For each tree arc $(x,y)$ there is also a second
option. Let $p$ and $q$ be the other ends of the paths starting at $x$
and $y$, respectively. These paths are distinct, and neither $p$ nor $q$
is marked. We can either keep the two paths separate or join them with
the edge $xy$. In the former case we attach all four ends to their
images under $w$, and in the latter case we attach just $p$ and $q$.
See Figure~\ref{fig:choices}. Different tree arcs use disjoint pairs of
paths, so we can make their choices independently. All other paths are
attached at both ends.

\begin{figure}[ht]
\centering
\setlength{\unitlength}{1pt}
\begin{picture}(374,96)
  \hseg{46}{78}{82}\hseg{46}{40}{82}
  \dashseg{12}{78}{7}\dashseg{12}{40}{7}\dashseg{128}{78}{7}\dashseg{128}{40}{7}
  \vertexat{12}{78}\vertexat{46}{78}\vertexat{128}{78}\vertexat{162}{78}
  \vertexat{12}{40}\vertexat{46}{40}\vertexat{128}{40}\vertexat{162}{40}
  \labelat{12}{90}{w(x)}\labelat{46}{90}{x}\labelat{128}{90}{p}\labelat{162}{90}{w(p)}
  \labelat{12}{28}{w(y)}\labelat{46}{28}{y}\labelat{128}{28}{q}\labelat{162}{28}{w(q)}
  \hseg{242}{78}{82}\hseg{242}{40}{82}
  \dashseg{324}{78}{7}\dashseg{324}{40}{7}
  {\color{linkblue}\vseg{241.65}{40}{38}}
  \vertexat{242}{78}\vertexat{324}{78}\vertexat{358}{78}
  \vertexat{242}{40}\vertexat{324}{40}\vertexat{358}{40}
  \labelat{242}{90}{x}\labelat{324}{90}{p}\labelat{358}{90}{w(p)}
  \labelat{242}{28}{y}\labelat{324}{28}{q}\labelat{358}{28}{w(q)}
  \put(87,7){\makebox(0,0){\small (a) Two paths}}
  \put(300,7){\makebox(0,0){\small (b) One path}}
\end{picture}
\caption{The two choices for $(x,y)$. The long horizontal segments
represent paths. The dashed edges attach them to middle vertices. Only
the attachments at $w(x)$ and $w(y)$ change.}\label{fig:choices}
\end{figure}
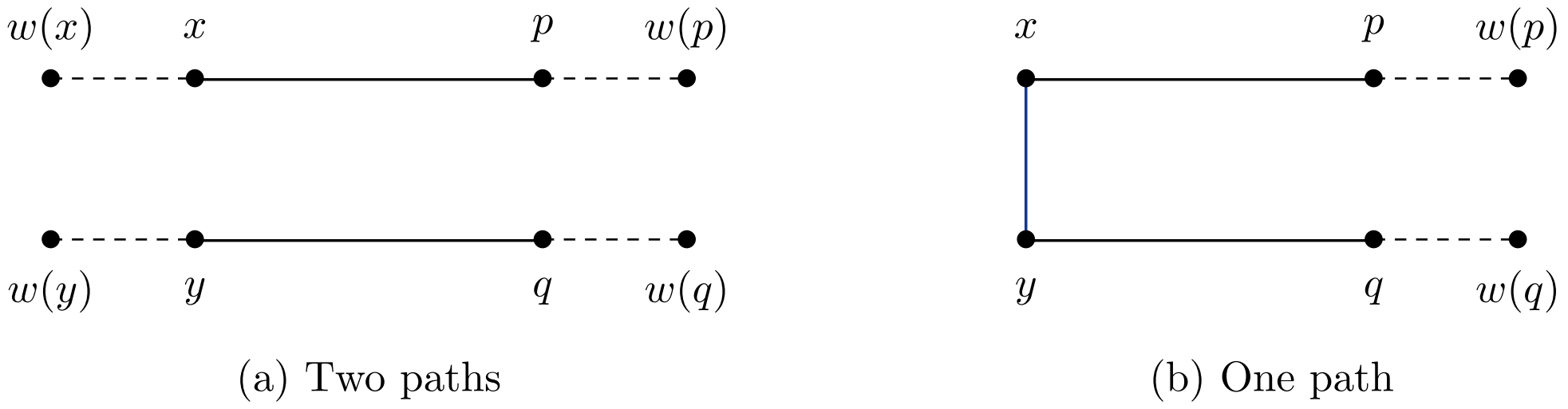

For any choices we obtain a collection $\PP$ of paths. Their ends are
distinct available vertices since $w$ is injective. Their interiors
partition the vertices outside $\bigcup_{H\in J}V(H)$. Let $Q$ be the multigraph on $J$ with
one edge for each path in $\PP$, joining the parts containing its ends.
Thus the choices for an arc $(x,y)$ give, respectively,
\begin{equation}\label{eq:choices}
 \lambda(x)\lambda(p),\ \lambda(y)\lambda(q)
 \qquad\text{or}\qquad
 \lambda(p)\lambda(q).
\end{equation}
We will make $Q$ connected and all its degrees even.

Start with $T_1$ as a tree of temporary edges on $J$. Take any temporary
edge $\lambda(x)\lambda(y)$ and remove it from the current tree. The
sequence
\[
 \lambda(x),\ \lambda(p),\ \lambda(q),\ \lambda(y)
\]
starts on one side of the resulting cut and ends on the other. Some
two consecutive labels therefore give an edge crossing the cut. Each
such edge occurs in one of the choices in~\eqref{eq:choices}. Make that
choice and insert this crossing edge in the tree. If the choice gives
two edges, both will be in $Q$, though we only need one in the tree.
Repeating, we obtain a spanning tree consisting entirely of edges of
$Q$ which will be present whatever we do with $T_2$.

\proofpart{4}{Making every degree even}
For the second tree we use the parity argument of Chen, Folz and
Shan~\cite[Section~4.3, Stage~10]{CFS}. Initially keep the paths
separate for every arc of $T_2$. Interchanging
the two choices in~\eqref{eq:choices} changes the parity of the degrees
at $\lambda(x)$ and $\lambda(y)$ only. This holds even if some of the
other labels coincide, since the contributions at $\lambda(p)$ and
$\lambda(q)$ occur in both choices. Root $T_2$ and process its nonroot
vertices from the leaves upwards. When we reach a vertex of odd degree
in $Q$, change the choice for its parent edge. Its degree is now even
and will stay so. The root has even degree as well, by the handshaking
lemma.

If $J$ consists of a single part, every edge of $Q$ is a loop. In all
cases $\PP$ is nonempty, since we began with at least one outside path
and only ever joined distinct paths. Hence every part of $J$ has positive
even degree in $Q$.

\proofpart{5}{Omitting one vertex}
Choose any $H_0\in J$. By Lemma~\ref{lem:prepare}(i), $D_{H_0}$ contains
at least $0.0095|V(H_0)|>2K$ vertices of the second column, of which
fewer than $2K$ were released. Choose $b_i\in C_{H_0}$. Then $x=a_i$ belongs to
$A$. In Part~2 we joined $x$ to a vertex $y(x)$ in the same
column, say $y(x)=a_j$. We omit
\[
                         z=w(y(x))=b_j.
\]
The part containing $b_j$ need not be $H_0$. In its own part, $b_j$
is available since $a_j\notin X$, and $a_j$ is now internal to a path.
By injectivity of $w$, no other end could have used $b_j$.
This explains why we used neighbours in the same column.

We now apply Lemma~\ref{lem:glue} to $G+st$, marking $st$ even when
it is already present. Take the parts $H\in J$ and the paths in $\PP$.
Each path has two distinct available ends and contains an original
outside path in its interior. Their interiors cover exactly the vertices
outside the parts. The multigraph $Q$ is connected and has positive
even degree at each part. Put $R_H=V(H)\cap\{z\}$. The vertex $z$ is
available and is not a path end. For each $H$, every matching on its
path ends is therefore covered by Lemma~\ref{lem:prepare}(iii) with
$R=R_H$. Lemma~\ref{lem:glue} gives one cycle through all the paths
and all vertices except $z$. The marked edge $ts$ lies on one of the
paths, so removing it gives a Hamilton path in $G-z$ with ends $s,t$.
Since $z=b_j$, this is the required path.
\end{proof}

\begin{proof}[Proof of Theorem~\ref{thm:path}]
Write the original Hamilton path as $v_1,\ldots,v_n$. For each index
$j$ with $2\le j\le n-2$ and $v_j\in B_{s,t}(G)$, take the row
$(v_{j-1},v_j,v_{j+1},v_{j+2})$. Rows from the same residue class
of $j$ modulo four are disjoint. If a class contained more than $12Tk$
rows, Proposition~\ref{prop:rows} would supply one whose second vertex
can be omitted, contradicting the choice of $j$. There are four
classes and at most one further internal vertex, $v_{n-1}$. Hence
\[
 |B_{s,t}(G)|\le 4(12Tk)+1=48\cdot10^{112}\alpha(G)+1.\qedhere
\]
\end{proof}

\section{Concluding remarks}\label{sec:end}

\noindent\textbf{Repeated shortening.}
The single deletion in Theorem~\ref{thm:path} can be iterated. Let $G$
have independence number $k$, let $C_n$ be a Hamilton cycle of $G$, and
fix $e\in E(C_n)$. Put $r=48\cdot10^{112}k+3$. If $n>r$, then there
are cycles $C_\ell$ of every length $r\le\ell\le n$, all containing
$e$, such that
\[
       V(C_r)\subset V(C_{r+1})\subset\cdots\subset V(C_n).
\]
Indeed, if a current cycle $C_m$ has $m>r$ vertices, open it at $e$.
The graph induced by $V(C_m)$ has independence number at most $k$.
Of the $m-2$ internal vertices of the resulting path, at most
$48\cdot10^{112}k+1$ are exceptions. Delete one of the other vertices
and close the new path with $e$ to obtain $C_{m-1}$. Each step preserves
the inclusion of vertex sets and may change their cyclic order.

\medskip
\noindent\textbf{The number of exceptions.}
The optimal constant in Question~\ref{q:ks} is open. For fixed ends,
let $b(k)$ be the maximum of $|B_{s,t}(G)|$ over graphs with
$\alpha(G)=k$ and pairs $s,t$ joined by a Hamilton path. What is
$b(k)$ asymptotically? Theorem~\ref{thm:path} and the example in
Section~\ref{sec:intro} give
\[
               2k-2\le b(k)\le48\cdot10^{112}k+1 .
\]
\section*{Declaration of generative AI use}
AI tools were used to assist in discussing proof strategies, checking proofs, and polishing the exposition of this paper. The authors have carefully reviewed all outputs from these tools and take full responsibility for the mathematical content of the manuscript.

\end{document}